\documentclass[12pt,reqno,oneside]{amsart}
\usepackage{amsmath}
\usepackage{amssymb}
\usepackage[dvipsnames]{xcolor}
\usepackage{pgfplots}
\pgfplotsset{compat=1.18}
\usepackage{amsthm}
\usepackage{graphics}
\usepackage{eucal}
\usepackage{bm}
\usepackage[colorlinks]{hyperref}
\usepackage[capitalize,nameinlink,noabbrev]{cleveref}
\usepackage{mathrsfs}
\usepackage{color}
\usepackage[dvipsnames]{xcolor}
\usepackage{mathtools}
\usepackage{amsmath,amssymb,amsthm}
\usepackage{tikz-cd}
\usepackage{multicol}
\usepackage{xcolor}

\newtheorem{theorem}{Theorem}
\newtheorem{proposition}{Proposition}
\newtheorem{lemma}[theorem]{Lemma}

\theoremstyle{definition}
\newtheorem*{definition}{Definition}
\theoremstyle{plain}

\newcommand{\ep}{\epsilon}

\renewcommand{\b}{\mathrm{b}}

\newcommand{\diag}{\operatorname{diag}}

\newcommand{\supp}{\operatorname{supp}}

\newcommand{\cR}{\mathcal{R}}

\newcommand{\Leb}{\mathcal{L}}

\newcommand{\bv}{\mathbf{v}}

\newcommand{\f}{\mathbf{f}}

\newcommand{\Span}{\operatorname{Span}}

\newcommand{\Z}{\mathbb{Z}}
\newcommand{\R}{\mathbb{R}}
\newcommand{\N}{\mathbb{N}}

\newcommand{\X}{\mathbb{X}}

\title{Multiplicative Diophantine Approximation
	on Nondegenerate Planar Curves}
\author{Shreyasi Datta and Subhajit Jana}

\address{Indian Statistical Institute, 8th Mile Mysore Road, RVCE Post, Bangalore 560059, India}
\email{shreyasi@isibang.ac.in}
\email{s.jana@isibang.ac.in}

\date{\today}

\begin{document}
	\begin{abstract}
		We establish the divergence theory for multiplicative Diophantine
		approximation on any nondegenerate planar curve.
	\end{abstract}
	\maketitle
	\section{Introduction}
	
	Multiplicative Diophantine approximation originates from Littlewood's famous conjecture, which remains open despite significant progress in the last few decades \cite{EKL}. Given a monotonically decreasing function $\psi:\N\to(0,1)$, let
	\[
	W_2^\times(\psi):=\{(x,y)\in[0,1]^2:
	\|qx\|_{\Z}\,\|qy\|_{\Z}<\psi(q)
	\text{ for infinitely many }q\in\N\},
	\]
	where for $x\in\R$ we define
	$\|x\|_{\Z}:=\min_{p\in\Z}|x-p|.$	A metric result by 
	Gallagher \cite{Gallagher1962} states
	\[
	\Leb^2(W_2^\times(\psi))=
	\begin{cases}
		0,&\displaystyle\sum_{q=2}^\infty\psi(q)\log q<\infty,\\[4pt]
		1,&\displaystyle\sum_{q=2}^\infty\psi(q)\log q=\infty,
	\end{cases}
	\]
	where $\Leb^2$ denotes two-dimensional Lebesgue measure. Henceforth, $W_2^\times(\psi)$ denotes its $\Z^2$-periodic extension to $\R^2$. We call vectors in $W_2^\times(\psi)$ $\psi$-multiplicatively approximable. A natural
	question is whether the same convergence and divergence criteria
	hold with respect to the natural measure on a nondegenerate planar
	curve.
	
	In their seminal paper \cite{KM98}, Kleinbock and Margulis showed that almost every point on a \textit{nondegenerate} manifold is not very well multiplicatively approximable, meaning that it is not $\psi_{\ep}$-multiplicatively approximable for any $\ep>0$, where $\psi_\ep(q):=\tfrac{1}{q^{1+\ep}}$. For general $\psi$, the convergence case was established for rational quadrics by
	Beresnevich--Velani~\cite{BV2007}, and for nondegenerate planar
	curves by Badziahin--Levesley and Huang~\cite{BL2007, Huang2015}.
	More recently, Beresnevich, the first author, and Yang~\cite{BDY2026} proved the
	multiplicative convergence theorem for arbitrary nondegenerate
	manifolds. An independent proof of this result under certain smoothness
	assumptions was obtained by Chow--Srivastava--Technau--Yu~\cite{CSTY2026}, who also considered affine subspaces.
	
	Establishing the divergence theory remains a major open problem. For nondegenerate manifolds, the multiplicative divergence theory is essentially nonexistent, except for the work of Chow--Yu \cite{Chow-Yu-hypersurface} on hypersurfaces with nonvanishing Gaussian curvature in ambient dimension at least $5$. In the affine case, there are a handful of results. In a breakthrough paper, Chow and Yang \cite{ChowYang2024} studied this problem for lines in $\R^2$ with $\psi(q)=\tfrac{c}{q(\log q)^2}$, where $c>0$. Previously such results were obtained only for vertical lines; see \cite{BHV2020, CT2019}. More recently, \emph{generic} hyperplanes were studied in \cite{Chow-Yu-hypersurface}. To the best of our understanding, the methods of \cite{Chow-Yu-hypersurface} appear difficult to apply in low dimensions, even for hyperplanes and hypersurfaces.

	\vspace{5mm}

	Our main result establishes multiplicative divergence for nondegenerate planar curves (see \S \ref{subsec: nondegeneracy} for the definition), resolving a problem previously described as ``stubborn'' in \cite[p.~60]{BRV-expo}; see also \cite{HS2023}, \cite[\S 1.4.2]{Chow-Yu-hypersurface}, and \cite[p.~3]{BDY2026} for more recent mentions.
    
	\begin{theorem}\label{main thm}
	    Let $\mathcal{C}$ be a nondegenerate $C^3$ curve in $\R^2$, and let $\psi:\N\to(0,1)$ be a monotonically decreasing function with $\sum_{q=1}^\infty \psi(q)\log q=\infty$. Then almost every point on $\mathcal{C}$ is in $W_2^\times(\psi).$
	\end{theorem}

	\vspace{5mm}
	
	The main input in the proof of the above theorem is the following effective equidistribution result for one-parameter unipotents under a multi-parameter diagonal flow.
	
	Let $G=\mathrm{SL}(3,\R)$, $\Gamma=\mathrm{SL}(3,\Z)$ and
	$\X=G/\Gamma$. We write $m_\X$ for the $G$-invariant probability measure
	on $\X$. Let
	\[
	u(x,y)\coloneqq\begin{pmatrix}1&0&y\\0&1&x\\0&0&1\end{pmatrix},
	\qquad a(t,s)\coloneqq\diag(e^t,e^s,e^{-t-s}).
	\]
	We write $C_\b^m(\X)$ for the space of functions on $\X$ with bounded continuous
	derivatives of orders $0$ through $m$. We equip this function space with $d$-th Sobolev norms for $0\le d\le m$, denoted by $\|\cdot\|_{C_{\b}^d}$, as defined in
	\S\ref{subsec: differential norms}.
	
	\begin{theorem}[Effective equidistribution]\label{thm: effective}
    Let $U\subset\R$ be an open interval and let $f\in C^3(U)$. Suppose that $x\mapsto (x,f(x))$ is nondegenerate at $x_0\in U$. Then there exists an open neighbourhood $U_0\subset U$ of $x_0$ such that for every compact interval $I\subset U_0$
    there exist $m\in\N$ and $\eta>0$ such that, for every
    $0<t\leq s$, we have
    \begin{equation}\label{eq: effective input}
        \int_J \phi\left(a(t,s)u(x,f(x))\right)\,dx
        =|J|\int_\X \phi\,dm_\X
        +\mathrm{O}_{f,I}\left(e^{-\eta t}
        \|\phi\|_{C_\b^m}\right),
    \end{equation}
    uniformly for every subinterval $J\subset I$ and every
    $\phi\in C_\b^m(\X)$.
\end{theorem}

    \vspace{5mm}
	
	We point to the similarities between the statement of Theorem \ref{thm: effective} and those of \cite[Theorem 1.6]{ChowYang2024} and \cite[Corollary 1.6]{Yang2025}. The main input in our theorem is Yang's effective version of Ratner's equidistribution theorem~\cite[Theorem 1.2, Theorem 1.3]{Yang2025}. However, to the best of our understanding, the theorem cannot be deduced from the methods of Chow--Yang \cite{ChowYang2024}.
	
	The proof of Theorem \ref{main thm} follows, with some modifications, the strategy of \cite{ChowYang2024}, which in turn draws on the strategies developed by Beresnevich--Haynes--Velani \cite{BHV2020} and Kleinbock--Margulis \cite{KM96,KM99, KM18}.

	\section{Preliminaries}
	
	\subsection{Nondegeneracy}\label{subsec: nondegeneracy}
	
	We first recall the definition of a nondegenerate curve in $\R^2$, as introduced in \cite{KM98} and subsequently used, for example, in \cite[\S1.1]{BDV2007}.
	
	\begin{definition}[Nondegeneracy of a function and planar curve]
		Let $\ell\geq2$ be an integer, $U\subset\R$ an open interval, and
		$\f:U\to\R^2$ a $C^\ell$ map. We say that $\f$ is \emph{$\ell$-nondegenerate} at $x_0$ if there exists a neighbourhood $B_0$ of $x_0$ on which $\f$ is $C^\ell$ and
		\[
		\Span_{\R}\{\f^{(1)}(x_0),\ldots,\f^{(\ell)}(x_0)\}
		=\R^2.\] After shrinking $B_0$ if necessary, the same spanning condition holds at every $x\in B_0$. Moreover, $\f$ is called \emph{nondegenerate} at $x_0$ if it is
		$\ell$-nondegenerate for some $\ell$.
		The curve $\mathcal C$ parametrized as $\{\f(x)~|x\in U\}$ is called \emph{nondegenerate} if $\f$ is nondegenerate at 
		Lebesgue-almost every $x_0\in U$ with the same $\ell$.
	\end{definition}
	Without loss of generality, we assume that the nondegenerate curve $\mathcal{C}$ is parametrised by an immersion $\f:U \to \R^2$, where $U$ is an open set. By the inverse function theorem, we may work locally on a countable cover by graph charts $\f(x)=(x,f(x))$, interchanging the coordinates if necessary. Since $\mathcal{C}$ is nondegenerate, $\f$ is at least $C^2.$
	
	\subsection{Compact sets}
	In this section, we equip $\R^3$ with the Euclidean norm and its exterior powers
	with the induced norms. We also identify $\X$ with the space of unimodular lattices in $\R^3$. When the meaning is clear, we denote a coset $g\Gamma\in\X$ by its representative $g\in G$. Following \cite{Yang2025}, for
	$0<\varepsilon\leq1$ we define the compact sets in $\X$ as follows:
	\[
	\X_\varepsilon=\left\{\Lambda\in \X:
	\begin{array}{ll}
		\|\mathbf v\|\geq\varepsilon
		&\text{for all }\mathbf v\in\Lambda\setminus\{0\},\\
		\|\mathbf w\|\geq\varepsilon
		&\text{for all }\mathbf w\in\bigwedge^2\Lambda\setminus\{0\}
	\end{array}\right\}.
	\]
	
	\begin{lemma}\label{lem: third minimum}
		Let $\lambda_3(\Lambda)$ denote the third successive minimum of
		$\Lambda$. Then
		\begin{equation}\label{eq: third minimum compact}
			\{\Lambda\in \X:\lambda_3(\Lambda)<\varepsilon^{-1}\}
			\subset \X_{\varepsilon^2},
		\end{equation}
		for $0<\varepsilon\leq1$.
	\end{lemma}
	\begin{proof}
		Choose linearly independent $\mathbf v_1,\mathbf v_2,\mathbf v_3\in\Lambda$
		with $\|\mathbf v_i\|<\varepsilon^{-1}$. For any nonzero
		$\mathbf v\in\Lambda$, we can choose two vectors from $\{\mathbf v_i\}$ that, together with
		$\mathbf v$, are linearly independent. Since $\Lambda$ is unimodular, we have
		\[
		1\leq|\det(\mathbf v,\mathbf v_i,\mathbf v_j)|
		\leq\|\mathbf v\|\,\|\mathbf v_i\|\,\|\mathbf v_j\|
		<\|\mathbf v\|\varepsilon^{-2}.
		\]
		Thus $\|\mathbf v\|>\varepsilon^2$.
		
		In dimension three every integral two-vector is decomposable. So, we can write
		$0\neq\mathbf w=\mathbf w_1\wedge\mathbf w_2\in\bigwedge^2\Lambda$
		with $\mathbf w_1,\mathbf w_2\in\Lambda$.
		First of all, given linearly independent $\mathbf p_1,\mathbf p_2\in\Z^3$, by \cite[Lemma~2.2]{BD_upcoming}, there exists
		$0\neq\mathbf u_0\in\Z^3$ such that
		\[
		\mathbf u_0\cdot\mathbf p_j=0\quad(j=1,2),\qquad
		\|\mathbf u_0\|=\|\mathbf p_1\wedge\mathbf p_2\|.
		\]
		By \cite[Lemma~5.20]{BNY22} we also have, for every $\mathbf y\in\R^3$,
		\[
		|\mathbf u_0\cdot\mathbf y|
		=|\det(\mathbf p_1,\mathbf p_2,\mathbf y)|
		=\|\mathbf p_1\wedge\mathbf p_2\wedge\mathbf y\|.
		\]
		Let $\Lambda=g\Z^3$ for some $g\in G$, and
		$\mathbf w_j=g\mathbf p_j$.
		Then for $\mathbf u:=g^{-\top}\mathbf u_0$ we have
		$\mathbf u\cdot\mathbf v\in\Z$ for every $\mathbf v\in\Lambda$,
		and $\mathbf u\cdot\mathbf w_j=0$ for $j=1,2$.
		Thus $\mathbf n=\mathbf u/\|\mathbf u\|$ is a unit normal
		to the plane spanned by $\mathbf w_1,\mathbf w_2$.
		Since $\det g=1$, we deduce
		\[
		\|\mathbf u\|
		=|\mathbf u\cdot\mathbf n|
		=|\mathbf u_0\cdot g^{-1}\mathbf n|
		=|\det(\mathbf p_1,\mathbf p_2,g^{-1}\mathbf n)|
		=|\det(\mathbf w_1,\mathbf w_2,\mathbf n)|
		=\|\mathbf w\|.
		\]
		Note that for some $i$, the integer $\mathbf u\cdot\mathbf v_i$ is nonzero,
		because the $\mathbf v_i$ span $\R^3$. Hence
		\[
		1\leq|\mathbf u\cdot\mathbf v_i|
		\leq\|\mathbf u\|\,\|\mathbf v_i\|
		<\|\mathbf w\|\varepsilon^{-1}.
		\]
		Consequently, $\|\mathbf w\|>\varepsilon\geq\varepsilon^2$, which proves
		\eqref{eq: third minimum compact}.
	\end{proof}
	
	\subsection{Conjugation relations}
	
	For $\Lambda=g\Z^3$, we define its \emph{dual lattice} to be
	\[
	\Lambda^*\coloneqq g^{-\top}\Z^3.
	\]
	Let
	\[
	\sigma\coloneqq\begin{pmatrix}0&0&1\\0&1&0\\1&0&0\end{pmatrix},
	\qquad g^\star\coloneqq\sigma g^{-\top}\sigma.
	\]
	Since $\sigma$ is orthogonal and $\sigma\Z^3=\Z^3$, we have
	\begin{equation}\label{eq: duality}
		g^\star\Z^3=\sigma\Lambda^*,\qquad
		\lambda_i(g^\star\Z^3)=\lambda_i(\Lambda^*)
		\qquad(i=1,2,3).
	\end{equation}
	We use Mahler's duality theorem
	\cite[Theorem~3.2]{BY2023}, which in dimension three gives
	\begin{equation}\label{eq: Mahler duality}
		1\leq\lambda_3(\Lambda)\lambda_1(\Lambda^*)\leq36.
	\end{equation}
	Let us define
	\[
	\begin{aligned}
		a_0(r)&\coloneqq\diag(e^r,e^{-r/2},e^{-r/2}),\\
		a(r)&\coloneqq\diag(1,e^{r/2},e^{-r/2}),
	\end{aligned}
	\]
	and
	\[
	U_{13}(v)\coloneqq\begin{pmatrix}1&0&v\\0&1&0\\0&0&1\end{pmatrix},\quad
	U_{12}(v)\coloneqq\begin{pmatrix}1&v&0\\0&1&0\\0&0&1\end{pmatrix},\quad
	U_{23}(v)\coloneqq\begin{pmatrix}1&0&0\\0&1&v\\0&0&1\end{pmatrix}.
	\]
	Direct multiplication gives the following conjugation identities
	\begin{equation}\label{eq: a0 conjugation}
		a_0(r)U_{23}(v)a_0(-r)=U_{23}(v),
	\end{equation}
	and
	\begin{equation}\label{eq: a conjugation}
		a(r)U_{23}(v)a(-r)=U_{23}(e^rv).
	\end{equation}
	For $t,s,v\in\R$, we also have
	\begin{equation}\label{eq: two parameter conjugation}
		\begin{aligned}
			a(t,s)&=a(2s+t)a_0(t),\\
			a(t,s)U_{13}(v)a(-t,-s)&=U_{13}(e^{2t+s}v),\\
			a(t,s)U_{12}(v)a(-t,-s)&=U_{12}(e^{t-s}v).
		\end{aligned}
	\end{equation}
	We also have
	\begin{equation}\label{eq: unipotent relations}
		U_{12}(v)U_{23}(w)=U_{13}(vw)U_{23}(w)U_{12}(v),\qquad
		u(x,f(x))=U_{13}(f(x))U_{23}(x).
	\end{equation}

	\subsection{Differential operators and norms}\label{subsec: differential norms}
	We realize $X\in\mathfrak{sl}_3(\R)$ as a first-order differential operator on differentiable functions on $G$ or $\X$ via
	\[
	Xh(y):=\partial_{r=0}h(\exp(rX)y).
	\]
	For $m\in\N$ and $h\in C^m(\X)$, we define
	\[
	\|h\|_{C_\b^m}:=\sum_{\operatorname{ord}(D)\leq m}\|Dh\|_{L^\infty},
	\qquad
	S_{2,m}(h)=\|h\|_{2,m}:=
	\sum_{\operatorname{ord}(D)\leq m}\|Dh\|_{L^2},
	\]
	where $D$ ranges over monomials in a fixed basis of Lie algebra
	differential operators, including the identity; different choices of bases
	give equivalent norms. For the subgroup $U_{13}$, we define
	\[
	D_{U_{13}}h(y):=\partial_{r=0}h(U_{13}(r)y).
	\]
	Then it follows that
	\begin{equation}\label{eq: directional derivative bound}
		\|D_{U_{13}}h\|_{L^\infty}\ll\|h\|_{C_\b^1}.
	\end{equation}
	
	For $(h\circ g)(y):=h(gy)$, we record the standard bounds
	\begin{equation}\label{eq: equidistribution norm bounds}
		\begin{split}
			\|h\circ g\|_{C_\b^m}
			&\ll_m\max\{1,\|\operatorname{Ad}(g)\|_{\mathrm{op}}\}^{m}
			\|h\|_{C_\b^m},\\
			\|h_1h_2\|_{C_\b^m}
			&\ll_m\|h_1\|_{C_\b^m}\|h_2\|_{C_\b^m}.
		\end{split}
	\end{equation}
	Here $\operatorname{Ad}(g)V=gVg^{-1}$, and $\|\cdot\|_{\mathrm{op}}$
	is the operator norm induced by the Frobenius norm on
	$\mathfrak{sl}_3(\R)$. In particular,
	\begin{equation}\label{eq: diagonal adjoint norm}
		\max\{1,\|\operatorname{Ad}(a(u,v))\|_{\mathrm{op}}\}^{m}
		\leq e^{2m(|u|+|v|)}.
	\end{equation}
	
	For $\theta\in C_c^\infty(G)$ and bounded measurable $h$ on $\X$, we define
	\[
	(\theta\ast h)(x):=\int_G\theta(g)h(g^{-1}x)\,dg,
	\]
	where $dg$ is a fixed left Haar measure on $G$. Since
	$D(\theta\ast h)=(D\theta)\ast h$, Young's inequality gives
	\begin{equation}\label{eq: convolution kernel bound}
		\|\theta\ast h\|_{C_\b^m}
		\ll_m\left(\sum_{\operatorname{ord}(D)\leq m}
		\|D\theta\|_{L^1}\right)\|h\|_{L^\infty}.
	\end{equation}
	If $\theta$ is nonnegative, $L^1$-normalized, and
	$\supp\theta\subset K$ for a fixed compact $K\subset G$, then
	\begin{equation}\label{eq: convolution function bound}
		\|\theta\ast h\|_{C_\b^m}\ll_{K,m}\|h\|_{C_\b^m}.
	\end{equation}
	These bounds are uniform in the supports of the functions on $\X$.

	\subsection{Effective equidistribution of unipotent orbits}
	We use the following form of Yang's theorem \cite[Theorem~1.3]{Yang2025}
	with the Sobolev norm defined above.
	\begin{proposition}
		\label{thm: Yang equidistribution}
		There exist $m\geq3$, $\eta_0>0$, and $T_0>1$ such that for every
		$T\geq T_0$ and $x_0\in \X$, at least one of the following holds:
		\begin{enumerate}
			\item For every $h\in C_c^\infty(\X)$,
			\begin{equation}\label{eq: Yang translated estimate}
				\int_{-1/2}^{1/2}h(a(T)U_{23}(r)x_0)\,dr
				=\int_\X h\,dm_\X+O\left(e^{-\eta_0T}\|h\|_{C_\b^m}\right),
			\end{equation}
			with an implied constant independent of $\supp h$.
			\item For some $\ell$ with $0.99T\leq|\ell|\leq1.01T$,
			\[
			a_0(\ell/3)x_0\notin \X_{e^{-|\ell|(1/3-10^{-5})}}.
			\]
		\end{enumerate}
	\end{proposition}
	
	\begin{proof}
		The above proposition is from \emph{loc. cit}.\ other than explication of the Sobolev norm and dependence of the implied constants in \eqref{eq: Yang translated estimate}, which are required for our purpose. The compact set in Case (2) is slightly smaller than the one in \cite[Theorem 1.3]{Yang2025}\footnote{This was communicated to us by the author of \cite{Yang2025}}. 
		
		The Sobolev norm in Yang's theorem may be taken as
		\begin{equation}\label{eq: Yang Sobolev norm}
			\mathcal S(h):=\|h\|_{C_\b^m}+S_{2,m}(h)
		\end{equation}
		for a fixed $m\geq3$, after adjusting $\eta_0$ and $T_0$ if necessary.
		Since $m_\X$ is a probability measure, we have
		\begin{equation*}
			\|h\|_{C_\b^m}\leq\mathcal S(h)\leq2\|h\|_{C_\b^m}.
		\end{equation*}
		The choice \eqref{eq: Yang Sobolev norm} follows from \cite[Proposition~3.1 and the proof of
		Theorems~1.2--1.3]{Yang2025}, using
		\cite[Proposition~4.2]{LM2023}, and the unweighted matrix-coefficient
		estimates in \cite[Equation~(3.6) and Corollary~3.7]{KL2023}. The analytic estimate in \cite[Proposition~3.1]{Yang2025} involves
		only $\mathcal S(h)$, while the approximation in
		\cite[Equation~(12.5)]{Yang2025} costs $O(\beta\|h\|_{C_\b^1})$, where $\beta$ is Yang's parameter in that estimate.
		The discarded portions of the orbit in the final proof of
		\cite[Theorem~1.3]{Yang2025} contribute at most their mass times
		$\|h\|_{L^\infty}$, so the constant in
		\eqref{eq: Yang translated estimate} is independent of $\supp h$.
	\end{proof}

\subsection{Quantitative nondivergence}

We record the following consequence of the quantitative nondivergence estimate in \cite[Theorem 1.4]{BKM}.

\begin{proposition}\label{thm: BKM}
	Let $f$, $U$ and $x_0$ be as in Theorem~\ref{thm: effective}. There exists a neighbourhood $U_0$ of $x_0$ such that for every compact interval $I\subset U_0$ the following holds with constants $C=C(f,x_0,I)>0$ and
	$\alpha_0=\alpha_0(f,x_0)>0$.
	For parameters satisfying
	\begin{equation*}
		\begin{gathered}
			0<\Delta\leq1,\qquad K>0,\qquad T_1\geq T_2\geq1,\\
			\Delta^2<KT_2,\qquad \Pi:=\Delta KT_2\leq1, 
		\end{gathered}
	\end{equation*}
	define
	\begin{equation}\label{eq: BKM solution set}
		\mathcal A_f(I;\Delta,K,T_1,T_2):=
		\left\{x\in I:
		\begin{array}{l}
			\exists(a_2,a_1)\in\Z^2\setminus\{0\},\ p\in\Z,\\
			|a_2f(x)+a_1x-p|<\Delta,\\
			|a_2f'(x)+a_1|<K,\\
			|a_2|<T_2,\quad |a_1|<T_1
		\end{array}\right\}.
	\end{equation}
	 Then \begin{equation}\label{eq: BKM measure bound}
		|\mathcal A_f(I;\Delta,K,T_1,T_2)|
\leq C\max\{\Delta,\Pi^{1/3}\}^{\alpha_0}|I|.
	\end{equation}
\end{proposition}

	\section{Proof of Theorem~\ref{thm: effective}}
	\subsection{Linearisation of the curve}
	Let $x_*$ denote the nondegenerate point in
Theorem~\ref{thm: effective}, and let $U_0$ be the
neighbourhood of $x_*$ supplied by Proposition~\ref{thm: BKM}.
Fix a compact interval $I\subset U_0$, a subinterval
$J\subset I$, a point $x_0\in J$, and $0<t\leq s$.
We define
	\[
	\widetilde u(x_0)\coloneqq
	\begin{pmatrix}
		1&-f'(x_0)&f(x_0)-f'(x_0)x_0\\
		0&1&x_0\\
		0&0&1
	\end{pmatrix},
	\qquad
	R_{x_0}(x)=f(x)-f(x_0)-f'(x_0)(x-x_0).
	\]
	Since $f\in C^2(U)$, Taylor's theorem gives
	\begin{equation}\label{eq: equidistribution Taylor remainder}
		|R_{x_0}(x)|\leq\tfrac12\|f''\|_{\infty,I}|x-x_0|^2,
		\qquad
		|R_{x_0}'(x)|\leq\|f''\|_{\infty,I}|x-x_0|,
	\end{equation}
	for every $x\in J$.
	By \eqref{eq: unipotent relations}, we obtain
	\begin{equation*}
		u(x,f(x))=U_{13}(R_{x_0}(x))U_{12}(f'(x_0))U_{23}(x-x_0)\widetilde u(x_0).
	\end{equation*}
	Also, using \eqref{eq: two parameter conjugation},
	\eqref{eq: a0 conjugation}, and \eqref{eq: a conjugation}, we obtain
	\begin{align}\label{eq: rescaled curve factorisation}
		a(t,s)u(x,f(x))
		&=U_{13}(e^{2t+s}R_{x_0}(x))U_{12}(e^{t-s}f'(x_0))
		a(2s+t)U_{23}(x-x_0)a_0(t)\widetilde u(x_0)\nonumber\\
		&=U_{13}(e^{2t+s}R_{x_0}(x))U_{12}(e^{t-s}f'(x_0))
		a(t)U_{23}(e^{2s}(x-x_0))
		a(2s)a_0(t)\widetilde u(x_0).
	\end{align}
	
	We partition $J$ into intervals $J_i$ of length $e^{-2s}$ and a final
	interval $J'$ of length less than $e^{-2s}$.
	There are $\lfloor |J|e^{2s}\rfloor$ full intervals. Thus for $h\in C_c^\infty(\X)$ we have
	\begin{equation}\label{eq: equidistribution partition}
		\int_Jh\big(a(t,s)u(x,f(x))\big)\,dx
		=\sum_i\int_{J_i}h\big(a(t,s)u(x,f(x))\big)\,dx+O\left(e^{-2s}\|h\|_{L^\infty}\right).
	\end{equation}
	Let $x_i$ be the midpoint of $J_i$ and abbreviate
	\[
	z_i:=a(2s)a_0(t)\widetilde u(x_i),\qquad
	b_i:=e^{t-s}f'(x_i),
	\]
	\[
	w_i(z):=e^{2t+s}R_{x_i}(x_i+e^{-2s}z),
	\qquad |z|\leq\tfrac12.
	\]
	Making the change of variables $z=e^{2s}(x-x_i)$ and using
	\eqref{eq: rescaled curve factorisation} with $x_0=x_i$, we write
	\begin{equation}\label{eq: exact curved integral}
		\int_{J_i}h\big(a(t,s)u(x,f(x))\big)\,dx
		=e^{-2s}\int_{-1/2}^{1/2}
		h\bigl(U_{13}(w_i(z))U_{12}(b_i)a(t)U_{23}(z)z_i\bigr)\,dz.
	\end{equation}
	Since $t\leq s$, we have $|b_i|\leq\|f'\|_{\infty,I}$. Moreover,
	from \eqref{eq: equidistribution Taylor remainder} we obtain
	\begin{equation}\label{eq: variable translation bounds}
		|w_i(z)|\leq\tfrac12\|f''\|_{\infty,I}e^{2t-3s}z^2,
		\qquad |w_i'(z)|\leq\|f''\|_{\infty,I}e^{2t-3s}|z|.
	\end{equation}
	Let us define
    \begin{equation}\label{eq:def-Hi}
        H_i:=h(U_{12}(b_i)\cdot)\in C_c^\infty(\X).
    \end{equation}
	Once again, by the mean value theorem, uniformly for $|z|\leq1/2$, we have
	\begin{equation*}
		\begin{split}
			&\bigl|h(U_{13}(w_i(z))U_{12}(b_i)a(t)U_{23}(z)z_i)
			-h(U_{12}(b_i)a(t)U_{23}(z)z_i)\bigr|\\
			&\qquad\leq |w_i(z)|\,\|D_{U_{13}}h\|_{L^\infty}\ll_{f,I}e^{-t}\|h\|_{C_\b^1},
		\end{split}
	\end{equation*}
	where the last
	inequality follows from \eqref{eq: directional derivative bound}
	and \eqref{eq: variable translation bounds}, using $2t-3s\le -t$.
	Integrating over
	$[-1/2,1/2]$ and multiplying by $e^{-2s}$ in
	\eqref{eq: exact curved integral} gives
	\begin{equation}\label{eq: linearised integral}
		\int_{J_i}h\big(a(t,s)u(x,f(x))\big)\,dx
		=e^{-2s}\int_{-1/2}^{1/2}H_i(a(t)U_{23}(z)z_i)\,dz
		+O_{f,I}\left(e^{-2s-t}\|h\|_{C_\b^1}\right).
	\end{equation}
	Since $\#\{J_i\}e^{-2s}\leq|J|$, the $i$-sum of the above errors is
	$O_{f,I}\left(|J|e^{-t}\|h\|_{C_\b^1}\right)$. Since the elements $U_{12}(b_i)$ range over a fixed compact set, it follows from \eqref{eq: equidistribution norm bounds} and Haar invariance that
	\begin{equation}\label{eq:equiv-hi-h}
	\int_\X H_i\,dm_\X=\int_\X h\,dm_\X,\qquad
	\|H_i\|_{C_\b^m}\ll_{f,I,m}\|h\|_{C_\b^m}.
	\end{equation}
	Thus, by \eqref{eq: equidistribution partition} and
	\eqref{eq: linearised integral}, we obtain
	\begin{equation}\label{eq: sum of linearised integrals}
		\int_Jh\big(a(t,s)u(x,f(x))\big)\,dx
		=e^{-2s}\sum_i\int_{-1/2}^{1/2}H_i(a(t)U_{23}(z)z_i)\,dz
		+O_{f,I}\left((e^{-2s}+|J|e^{-t})\|h\|_{C_\b^1}\right).
	\end{equation}

\subsection{The special intervals}\label{sec:spl-intervals}
Let $\widetilde{J}$ be the union of those intervals $J_i$ for which
\[
a_0(\ell/3)z_i\notin \X_{e^{-|\ell|(1/3-10^{-5})}}
\]
for some $\ell$ with
$0.99t\leq|\ell|\leq1.01t$.
Note that for
\begin{equation}\label{eq: exceptional diagonal}
	D_\ell\coloneqq a_0(\ell/3)a(2s)a_0(t)
	=\diag\left(e^{t+\ell/3},
	e^{s-t/2-\ell/6},e^{-s-t/2-\ell/6}\right)=:\diag(d_1,d_2,d_3),
\end{equation}
we have $a_0(\ell/3)z_i=D_\ell\widetilde u(x_i)$.
Fix a special interval $J_i$ and a corresponding $\ell$, and let
\[
\Lambda_\ell(y):=D_\ell\widetilde u(y)\Z^3.
\]
Since $\Lambda_\ell(x_i)\notin \X_{e^{-|\ell|(1/3-10^{-5})}}$,
Lemma~\ref{lem: third minimum} gives
\begin{equation}\label{eq: special dual minimum}
	\lambda_3(\Lambda_\ell(x_i))\geq e^{|\ell|(1/6-10^{-5}/2)}
	\overset{\eqref{eq: Mahler duality}}{\Longrightarrow}
	\lambda_1(\Lambda_\ell(x_i)^*)\ll e^{-|\ell|(1/6-10^{-5}/2)}.
\end{equation}
Consequently, using \eqref{eq: duality} and noting that
\begin{equation*}
	D_\ell^\star\widetilde u(x_i)^\star
	=\diag(d_3^{-1},d_2^{-1},d_1^{-1})
	\begin{pmatrix}
		1&-x_i&-f(x_i)\\0&1&f'(x_i)\\0&0&1
	\end{pmatrix},
\end{equation*}
we deduce from \eqref{eq: special dual minimum} the existence of
$(a_2,a_1,p)\in\Z^3\setminus\{0\}$ satisfying
\begin{equation}\label{eq: midpoint dual bounds}
	\begin{cases}
		|a_2f(x_i)+a_1x_i-p|\ll e^{-|\ell|(1/6-10^{-5}/2)}d_3,\\
		|a_2f'(x_i)+a_1|\ll e^{-|\ell|(1/6-10^{-5}/2)}d_2,\\
		|a_2|\ll e^{-|\ell|(1/6-10^{-5}/2)}d_1.
	\end{cases}
\end{equation}
From \eqref{eq: exceptional diagonal} we write
\begin{equation}\label{eq: special propagation ratios}
	\begin{gathered}
		d_2e^{-2s}=d_3,\\
		\tfrac{d_1e^{-4s}}{d_3}=\tfrac{d_1e^{-2s}}{d_2}
		=e^{3t/2-3s+\ell/2}\leq e^{-0.995t}<1,
	\end{gathered}
\end{equation}
where the last estimate follows since $\ell\leq1.01t$ and $s\ge t$.
On the other hand, 	since $J_i$ has length $e^{-2s}$ and centre $x_i$, we have
$|x-x_i|<e^{-2s}$ for every $x\in J_i$.
Thus, using Taylor's expansion along with
\eqref{eq: midpoint dual bounds} and \eqref{eq: special propagation ratios}, we deduce
\begin{equation*}
	\begin{split}
		|a_2f(x)+a_1x-p|&\leq |a_2f(x_i)+a_1x_i-p|+|a_2f'(x_i)+a_1|e^{-2s}
		+\tfrac12\|f''\|_{L^\infty(I)}|a_2|e^{-4s}\\
		&\ll e^{-|\ell|(1/6-10^{-5}/2)}
		\bigl(d_3+d_2e^{-2s}+\|f''\|_{L^\infty(I)}d_1e^{-4s}\bigr)\\
		&\ll_{f,I}e^{-|\ell|(1/6-10^{-5}/2)}d_3;
	\end{split}
\end{equation*}
and similarly,
\begin{equation}\label{eq: cusp propagation 2}
	\begin{split}
		|a_2f'(x)+a_1|&\leq |a_2f'(x_i)+a_1|
		+\|f''\|_{L^\infty(I)}|a_2|e^{-2s}\\
		&\ll e^{-|\ell|(1/6-10^{-5}/2)}
		\bigl(d_2+\|f''\|_{L^\infty(I)}d_1e^{-2s}\bigr)\\
		&\ll_{f,I}e^{-|\ell|(1/6-10^{-5}/2)}d_2.
	\end{split}
\end{equation}
Let $\varepsilon_\ell
:=C_{f,I}e^{-|\ell|(1/6-10^{-5}/2)}$,
where $C_{f,I}$ is a sufficiently large constant majorizing the implied constants in
\eqref{eq: midpoint dual bounds}--\eqref{eq: cusp propagation 2}.
In particular, it follows that
\begin{equation}\label{eq: dual BKM system}
	\begin{cases}
		|a_2f(x)+a_1x-p|<\varepsilon_\ell d_3,\\
		|a_2f'(x)+a_1|<\varepsilon_\ell d_2,\\
		|a_2|<\varepsilon_\ell d_1,
	\end{cases}
\end{equation}
for every $x\in J_i$.
Consequently,
\begin{equation*}
	\begin{split}
		&\widetilde{J}\subset\mathcal E:=\{x\in I:
		\text{ there exist }(a_2,a_1,p)\in\Z^3\setminus\{0\}\\
		&\qquad\text{and }\ell\text{ with }0.99t\leq|\ell|\leq1.01t
		\text{ satisfying }\eqref{eq: dual BKM system}\}.
	\end{split}
\end{equation*}

Our goal is now to estimate the measure of $\widetilde{J}$ using quantitative nondivergence as in Proposition \ref{thm: BKM}. Below we choose the parameters $\Delta, K, T_i$ in Proposition \ref{thm: BKM} according to the sign of $\ell$, recalling that $0.99t\leq|\ell|\leq1.01t$. We use the fact that
$$|a_1|\leq|a_2f'(x)+a_1|+\|f'\|_{L^\infty(I)}|a_2|.$$
The parameter choices below are allowed to be multiplied by fixed sufficiently
large constants depending only on $f,I$.

\begin{subequations}\label{eq: BKM parameters}
	\noindent\textit{Case (i): $\ell>0$.}
	We have $\varepsilon_\ell\ll_{f,I}e^{-0.16t}$. Substituting
	\eqref{eq: exceptional diagonal} in \eqref{eq: dual BKM system},
	we choose
	\begin{equation}\label{eq: BKM positive parameters}
		\begin{split}
			\Delta&=e^{-s-0.8t},\qquad K=e^{s-0.8t},\\
			T_2&=e^{1.2t},\qquad T_1=K+T_2.
		\end{split}
	\end{equation}
	
	\noindent\textit{Case (ii): $\ell<0$.}
	Since $|\ell|=-\ell$, we similarly choose
	\begin{equation}\label{eq: BKM negative parameters}
		\begin{split}
			\Delta&=e^{-s-0.49t},\qquad K=e^{s-0.49t},\\
			T_2&=e^{0.51t},\qquad T_1=K+T_2.
		\end{split}
	\end{equation}
\end{subequations}
For the two choices in \eqref{eq: BKM parameters},
$\Delta^2/(KT_2)\asymp_{f,I}e^{-3s-2t}$ and
$\Delta^2/(KT_2)\asymp_{f,I}e^{-3s-t}$, respectively, so
$\Delta^2<KT_2$ for sufficiently large $t$.
Thus, for $\ell>0$, \eqref{eq: BKM positive parameters} gives
$\Pi\ll_{f,I}e^{-0.4t}$. For $\ell<0$,
\eqref{eq: BKM negative parameters} gives
$\Pi\ll_{f,I}e^{-0.47t}$. Hence
\[
\max\{\Delta,\Pi^{1/3}\}\ll_{f,I}e^{-t/10},
\]
uniformly in $\ell$ over the two choices in \eqref{eq: BKM parameters}.
For sufficiently large $t$, depending only on $f,I$, the enlarged parameters
satisfy $\Delta,\Pi\leq1$ and $(a_2,a_1)\neq(0,0)$. So, in this case, $\mathcal E$ lies in the union
of the two fixed sets of the form \eqref{eq: BKM solution set} corresponding to the two signs of $\ell$. For bounded $t$, we use the trivial estimate
$|\mathcal E|\leq|I|$.
Thus, applying \eqref{eq: BKM measure bound}, we deduce
\begin{equation}\label{eq: special interval measure}
	|\widetilde{J}|\leq|\mathcal E|
	\ll_{f,I}e^{-\alpha t},
\end{equation}
for some $\alpha>0$.

	\subsection{Completion of the proof for test functions}
	Let $T_0$ be as in Proposition \ref{thm: Yang equidistribution} and suppose that $t\geq T_0$. Let $i$ be such that $J_i\nsubseteq \widetilde{J}$, that is, $J_i$ is not one of the special intervals defined in \S\ref{sec:spl-intervals}. Moreover, let $H_i$ be as in \eqref{eq:def-Hi}. Then, applying \eqref{eq: Yang translated estimate} and \eqref{eq:equiv-hi-h}, we obtain
	\[\int_{-1/2}^{1/2}H_i(a(t)U_{23}(z)z_i)\,dz
	=\int_\X h\,dm_\X+
	O_{f,I}\left(e^{-\eta_0t}\|h\|_{C_\b^m}\right).
	\]
    Thus, summing over all such $i$ and using $
    \#\{J_i\}e^{-2s}\le |J|$, we obtain
	\begin{equation}\label{eq:main-cor-equid}
			e^{-2s}\sum_{i\,:\,J_i\nsubseteq\widetilde{J}}
			\int_{-1/2}^{1/2}H_i(a(t)U_{23}(z)z_i)\,dz
			=e^{-2s}\sum_{i\,:\,J_i\nsubseteq\widetilde{J}}\int_\X h\,dm_\X
			+O_{f,I}\left(|J|e^{-\eta_0t}\|h\|_{C_\b^m}\right).
	\end{equation}
    Now note that
    $$e^{-2s}\#\{i\,:J_i\nsubseteq\widetilde{J}\}=|J|+O\left(|\widetilde{J}|+|J'|\right)=|J|+O_{f,I}\left(e^{-2s}+e^{-\alpha t}\right),$$
    which follows from \eqref{eq: special interval measure}. Using $m_\X(h)\le \|h\|_{L^\infty}$ we deduce from \eqref{eq:main-cor-equid} that
    \begin{multline*}
			e^{-2s}\sum_{i\,:\,J_i\nsubseteq\widetilde{J}}
			\int_{-1/2}^{1/2}H_i(a(t)U_{23}(z)z_i)\,dz
			=|J|\int_\X h\,dm_\X
			\\+O_{f,I}\left(|J|e^{-\eta_0t}\|h\|_{C_\b^m}\right)+O_{f,I}\left((e^{-2s}+e^{-\alpha t})\|h\|_{L^\infty}\right).
	\end{multline*}
    Finally, summing over $i$ with $J_i\subseteq\widetilde{J}$ as defined in \S\ref{sec:spl-intervals} and using \eqref{eq:equiv-hi-h}, we obtain
    $$e^{-2s}\sum_{i\,:\,J_i\subseteq\widetilde{J}}
			\int_{-1/2}^{1/2}H_i(a(t)U_{23}(z)z_i)\,dz
			\ll |\widetilde{J}|\|h\|_{L^\infty}\ll_{f,I}e^{-\alpha t}\|h\|_{L^\infty},$$
	where the last inequality follows from
	\eqref{eq: special interval measure}.
	Combining these estimates with \eqref{eq: sum of linearised integrals}
	and using $|J|\leq|I|$, we deduce
	\begin{equation}\label{eq: equidistribution Sobolev conclusion}
		\begin{split}
			&\left|\int_Jh\big(a(t,s)u(x,f(x))\big)\,dx
			-|J|\int_\X h\,dm_\X\right|\\
			&\qquad\ll_{f,I}
			(e^{-2s}+e^{-t}+e^{-\eta_0t}+e^{-\alpha t})\|h\|_{C_\b^m}
			\ll_{f,I}e^{-\eta t}\|h\|_{C_\b^m}
		\end{split}
	\end{equation}
	for some $\eta>0$, since $2s>t$.
	For bounded $t$, the same estimate follows from the trivial bound
	$2|I|\|h\|_{L^\infty}$, after enlarging the implied constant.
	
	\subsection{Extension to bounded functions}
	In this section, we extend the estimate \eqref{eq: equidistribution Sobolev conclusion} from $h\in C_c^\infty(\X)$ to $h\in C_\b^m(\X)$, as required in Theorem \ref{thm: effective}.
    
    Let us fix a nonnegative and $L^1$-normalized
	$\theta\in C_c^\infty(G)$ and define
	\[
	\chi_R:=\theta\ast\mathbf1_{\mathcal K_{1/R}},\qquad
	\mathcal K_{\varepsilon}:=
	\{\Lambda\in \X:\lambda_1(\Lambda)\geq\varepsilon\}.
	\]
    Thus $\chi_R\in C_c^\infty(\X)$ and $0\leq\chi_R\leq1$.
	By Mahler's compactness criterion, the sets $\mathcal K_{1/R}$ with $R\geq1$ form an increasing compact exhaustion of $\X$. Consequently, $\chi_R(x)\to1$ as $R\to\infty$ for every $x\in \X$. We also record
	\[
	\sup_R\|\chi_R\|_{C_\b^m}\ll_{\theta,m}1,
	\qquad
	\sup_R\|\chi_Rh\|_{C_\b^m}\ll_{\theta,m}\|h\|_{C_\b^m},
	\]
    which follow from \eqref{eq: convolution kernel bound} and
	\eqref{eq: equidistribution norm bounds}.
    
	For each smoothing parameter $0<\varepsilon\leq1$, we fix a nonnegative and $L^1$-normalized
	$\theta_\varepsilon\in C_c^\infty(G)$ that is supported in the
	$\varepsilon$-neighbourhood of the identity. Thus, $\theta_\varepsilon$ converges to the delta distribution at the identity as $\varepsilon\to 0$.
	Finally, we let
	$h_{R,\varepsilon}:=\theta_\varepsilon^\ast(\chi_Rh)\in C_c^\infty(\X)$, which converges pointwise to
	$\chi_Rh$ as $\varepsilon\to 0$. Moreover, from \eqref{eq: convolution function bound} it follows that
	\[
	\|h_{R,\varepsilon}\|_{C_\b^m}{\ll}_m
	\|\chi_Rh\|_{C_\b^m}
	\ll_{\theta,m}\|h\|_{C_\b^m}
	\]
	uniformly in $R$ and $\varepsilon$. Thus, applying
	\eqref{eq: equidistribution Sobolev conclusion} for $0<t\le s$ to $h_{R,\varepsilon}$ and using the preceding norm bound, we obtain
	\begin{equation*}
			\int_Jh_{R,\varepsilon}(a(t,s)u(x,f(x)))\,dx
			=|J|\int_\X h_{R,\varepsilon}\,dm_\X+ O\left(e^{-\eta t}\|h\|_{C_\b^m}\right),
	\end{equation*}
	where the implied constant is independent of $R$ and $\varepsilon$. Applying the dominated convergence theorem and passing to the limits, first $\varepsilon\to 0$ and then $R\to\infty$, we obtain the required statement in Theorem \ref{thm: effective}.

	\section{Proof of Theorem \ref{main thm} using Theorem \ref{thm: effective}}
	As discussed above, $\mathcal{C}=\{(x,f(x))~|~x\in U\}$, where $U$ is an open set in $\R$. We write
	\[
	W^\times(\psi):=\f^{-1}(W_2^\times(\psi))=\{x\in U:\|qx\|_{\Z}\,\|qf(x)\|_{\Z}<\psi(q)
	\text{ for infinitely many }q\in\N\},\] where $\f(x)=(x,f(x))$.

	For every nondegenerate point $x_0\in U$, we choose a bounded open
	interval $x_0\in U_0\subset U$ as in Theorem~\ref{thm: effective}.
	Since $\f$ is nondegenerate almost everywhere, by taking a
	countable subcover and exhausting each $U_0$ by compact intervals,
	it suffices to prove that $|W^\times(\psi)\cap I|=|I|$
	for every compact interval $I\subset U_0$.

    \subsection{The divergence condition on $\psi$}
	We extend $\psi$ to $[1,\infty)$ by $\psi(Q)=\psi(\lceil Q\rceil)$. Let $\phi(q):=1/(q(\log q)^{5/2})$ for $q\geq3$, and set
	$\phi(1)=\phi(2)=\phi(3)$. If $\tilde\psi=\max\{\psi,\phi\}$, then
	$\tilde\psi$ is non-increasing and $W^\times(\tilde\psi)=W^\times(\psi)\cup W^\times(\phi).$
	By \cite[Theorem~1.2]{BDY2026}, $W^\times(\phi)$ has
	Lebesgue measure zero. Thus, to prove Theorem~\ref{main thm}, we may
	assume without loss of generality that
	\begin{equation}\label{eq: starting lower bound}
		\psi(q)\geq\tfrac{1}{q(\log q)^{5/2}}\qquad(q\geq3).
	\end{equation}
	Since $\psi$ is monotonic,
	$
	\sum_{\lceil e^l\rceil\leq q<\lceil e^{l+3}\rceil}
	\psi(q)\log q\ll le^l\psi(e^l), ~\forall l\in \N.
	$
	Consequently,
	\begin{equation}\label{eq: div sum}
		\sum_{l\in3\N}le^l\psi(e^l)=\infty.
	\end{equation}
	Now let us define
	$\kappa(l):=\max\left\{
	\left\lfloor-\tfrac13\log(e^l\psi(e^l))\right\rfloor+1,1\right\}.
	$
	Then
	\begin{equation}\label{eq: target size}
		e^{-3\kappa(l)}<e^l\psi(e^l),\qquad
		e^{-3\kappa(l)}\asymp\min\{1,e^l\psi(e^l)\}.
	\end{equation}
	It follows from \eqref{eq: starting lower bound} and \eqref{eq: div sum}
	that, for all sufficiently large $l$,
	\begin{equation}\label{eq: kappa bounds}
		1\leq\kappa(l)\leq\tfrac56\log l+O(1)<\log l,
		\qquad \sum_{l\in3\N}le^{-3\kappa(l)}=\infty.
	\end{equation}
	For the last assertion, if $e^l\psi(e^l)\geq1$ infinitely often the
	sum diverges; otherwise it follows directly from \eqref{eq: div sum}.
	
	\subsection{Dani-type correspondence}
	
	The following is one side of the Dani correspondence that we require.
	\begin{lemma}\label{lem: dani}
		Suppose there are infinitely many triples $(s,t,l)\in\R_{\geq0}^2\times\N$ with
		$s+t=l+\kappa(l)$ and $s+t\to\infty$ for which
		there exists $(p_1,p_2,q)\in\Z^2\times\N$ such that
		\begin{equation}\label{eq: dynamic multi}
			\left\|a(t,s)u(x,y)
			\begin{pmatrix}-p_2\\-p_1\\q\end{pmatrix}\right\|
			\leq e^{-\kappa(l)}.
		\end{equation}
		Then $\|qx\|_{\Z}\,\|qy\|_{\Z}<\psi(q)$ for infinitely many $q\in\N$.
	\end{lemma}
	\begin{proof}
		From \eqref{eq: dynamic multi}, we get
		\[
		e^s|qx-p_1|\leq e^{-\kappa(l)},\qquad
		e^t|qy-p_2|\leq e^{-\kappa(l)},\qquad q\leq e^l.
		\]
		Thus, by \eqref{eq: target size} and monotonicity of $\psi$,
		\[
		\|qx\|_{\Z}\,\|qy\|_{\Z}
		\leq e^{-s-t-2\kappa(l)}
		=e^{-l-3\kappa(l)}<\psi(e^l)\leq\psi(q).
		\]
		Since $s+t\to\infty$, we have $l\to\infty$. If the same $q\in \N$ occurs for infinitely many $l$, then this fixed $q$ satisfies $\|qx\|_{\Z}\,\|qy\|_{\Z}=0$.
		Then every multiple $kq$, with $k\in\N$, satisfies the required inequality.
	\end{proof}
	
	For $t,s,l\in\N$ with $t+s=l+\kappa(l)$, let us define
	\[
	B(t,s,l):=\{x\in I: (x,f(x)) \text{ satisfies } \eqref{eq: dynamic multi} \text{ for some }(p_1,p_2,q)\in\Z^2\times\N\},
	\]
	which means $x\in B(t,s,l)$ iff $\lambda_1(a(t,s) u(x,f(x))\Z^3)\leq e^{-\kappa(l)}$, where $\lambda_1$ is the length of the shortest nonzero vector of a lattice in $\R^3$. 
	
	\subsection{A subsequence of $(t,s)$}
	Fix any $c\in(0,1)$. By Theorem~\ref{thm: effective},
\eqref{eq: effective input} holds, in particular, for every
$0<t\leq cs$.
	We follow \cite[\S3.3]{ChowYang2024}, with the necessary changes for a
	general $\psi$. We choose
	\begin{equation}\label{eq: choice of constants}
		c_1:=\tfrac c2,\qquad c_2:=c_1+\delta,\qquad
		0<\delta<\min\left\{\tfrac c4,\tfrac{\eta c_1}{16m}\right\},
		\qquad c_3:=\tfrac\delta4,
	\end{equation}
	where the derivative order $m$ is as in
	Theorem~\ref{thm: effective}.
	For $l\in3\N$, let $n_l:=l+\kappa(l)$. The monotonicity of $\psi$ gives
	$e^{l+3}\psi(e^{l+3})\leq e^3 e^l\psi(e^l)$.
	Using the integer rounding in the definition of $\kappa(\cdot)$, we get
	\[
	\kappa(l+3)\geq\kappa(l)-1,\qquad n_{l+3}-n_l\geq2.
	\]
	For $l\in3\N$, let us define
	\[
	\cR_l:=\{(t,s)\in\N^2:t+s=n_l,\ c_1s\leq t\leq c_2s\},
	\qquad \cR:=\bigcup_{l\in3\N}\cR_l.
	\]
	Thus each $(t,s)\in\cR$ determines a unique $l$. We write
	$\kappa=\kappa(l)$ and $B(t,s)=B(t,s,l)$. The conditions defining
	$\cR_l$ are equivalent to
	\[
	\tfrac{n_l}{1+c_2}\leq s\leq\tfrac{n_l}{1+c_1},\qquad t=n_l-s.
	\]
	Each integer $s$ in this interval gives exactly one pair. Hence
	\begin{equation}\label{eq: time count}
		\begin{split}
			\#\cR_l
			&=\left\lfloor\tfrac{n_l}{1+c_1}\right\rfloor
			-\left\lceil\tfrac{n_l}{1+c_2}\right\rceil+1\\
			&=\tfrac{c_2-c_1}{(1+c_1)(1+c_2)}n_l+O(1)\gg l,
		\end{split}
	\end{equation}
	since $n_l=l+O(\log l)$. Since $c_1\leq t/s\leq c_2$, every
	$(t,s)\in\cR_l$ also satisfies $t\asymp s\asymp l$.

	\subsection{Choice of times and pruning}
	Let us fix a subinterval $J\subset I$. Let us also define $d_{-\kappa}:=\diag(e^{-\kappa},e^{2\kappa},e^{-\kappa})$ and $d_\kappa:=d_{-\kappa}^{-1}$. Then $a(t^\ast,s^\ast)=a(t,s)d_{\kappa}$ where 
	\[
	s^\ast:=s-2\kappa,\qquad t^\ast:=t+\kappa.
	\] 
	
	By \eqref{eq: kappa bounds} and the definition of $\mathcal{R}$, we have $\kappa=\kappa(l)=O(\log l)=o(s)$.
	Hence by $t\leq c_2s$ and $c_2<c<1$, for all sufficiently large $l$,
	\[
	\begin{aligned}
		cs^\ast-t^\ast&=cs-t-(2c+1)\kappa
		\geq(c-c_2)s-(2c+1)\kappa>0,\\
		s^\ast-t^\ast&=s-t-3\kappa
		\geq(1-c_2)s-3\kappa\gg s.
	\end{aligned}
	\]
	In particular, $0<t^\ast=t+\kappa<cs^\ast$. These estimates and
	$\|f'\|_{L^\infty(I)}e^{t^\ast-s^\ast}\leq1/4$ hold for $t+s\geq T_0$,
	after increasing $T_0$ independently of $J$ if necessary. Taylor's formula
	$f(x+h)-f(x)=f'(x)h+O_{f,I}(h^2)$ gives, uniformly for $r\in[-3,3]$,
	\begin{equation}\label{eq: local calculation}
		\begin{split}
			&a(t^\ast,s^\ast)u(x+r e^{-2s^\ast-t^\ast},f(x+r e^{-2s^\ast-t^\ast}))\\
			&\quad=u\bigl(0,O_{f,I}(e^{-3s^\ast})\bigr)
			u\bigl(0,r f'(x)e^{t^\ast-s^\ast}\bigr)\\
			&\qquad\times u(r,0)a(t^\ast,s^\ast)u(x,f(x))=u(r, O_{f,I}(e^{t^\ast-s^\ast}))a(t^\ast,s^\ast) u(x,f(x)).
		\end{split}
	\end{equation}
	\begin{definition}[Partition interval]
 We divide $J$ into full intervals of length
	$L e^{-2s^\ast-t^\ast}$, with the exception of the final remainder interval, where $L$ is a sufficiently large fixed constant chosen in \eqref{eq: choice of L,beta}. We call such intervals partition intervals.
	\end{definition}

	\begin{definition}[Good points]
		A point $x$ in a partition interval is good if its
		distance from the endpoints is at least $2e^{-2s^\ast-t^\ast}$ and 
        \begin{equation*}
			a(t,s)d_{\kappa} u(x, f(x))\Z^3\in \mathcal{M},
		\end{equation*} where 
        \[
	\mathcal M:=\left\{\Lambda\in \X:
	\begin{array}{l}
		\text{there is }\bv=(v_1,v_2,v_3)\in\Lambda\text{ with}\\
		|v_1|,|v_2|<1/4,\quad 1/2<v_3<3/4
	\end{array}\right\},
	\] which is a nonempty open set in $\X.$
	\end{definition}
    The next lemma follows directly from the definition.
	\begin{lemma}\label{lem: sol to inhomo}
		If $x$ is a good point, then there exists $(b,a,q)\in \Z^3$ such that 
		$$\begin{aligned}
			&\vert qf(x)-b\vert< \tfrac{1}{4}e^{-t-\kappa},\\
			& \vert qx-a\vert< \tfrac{1}{4}e^{-s}e^{2\kappa},\\
			& \tfrac{1}{2}e^{l}< q < \tfrac{3}{4}e^{l}.
		\end{aligned}$$ 
	\end{lemma}

	We call a partition interval good if
	it contains a good point. If $x$ is a good point and $a(t^\ast, s^\ast)\left(u(x,f(x))(-b,-a,q)^\top\right)=(v_1,v_2,v_3)^\top$
	as in Lemma \ref{lem: sol to inhomo}, then
	\[
	r^\ast=-\tfrac{v_2}{v_3},\qquad
	I_x=\left[x+r^\ast e^{-2s^\ast-t^\ast}-\tfrac {e^{-3\kappa}}{4} e^{-2s^\ast-t^\ast},
	x+r^\ast e^{-2s^\ast-t^\ast}+\tfrac {e^{-3\kappa}}{4} e^{-2s^\ast-t^\ast}\right].
	\]  
    If a partition interval does not contain any good point, we call it a bad partition interval.

\begin{lemma}
    For sufficiently large $l$, if $x$ is a good point as above, then
    $$I_x\subset B(t,s).$$
\end{lemma}
\begin{proof}
    
	Since $|r^\ast|<1/2$, $I_x$ is inside its partition interval, as $x$ is
	at least $2e^{-2s^\ast-t^\ast}$ away from the endpoints of this partition interval.
	For $|r-r^\ast|\leq \tfrac {e^{-3\kappa}}{4} $, by \eqref{eq: local calculation},
	\[
	\begin{split}
		&a(t^\ast,s^\ast)u(x+r e^{-2s^\ast-t^\ast},f(x+r e^{-2s^\ast-t^\ast}))(-b,-a,q)^\top\\
		&\quad=\bigl(v_1+O_{f,I}(e^{t^\ast-s^\ast})v_3,\ v_2+rv_3,\ v_3\bigr)^\top.
	\end{split}
	\]
	Since $|v_2+rv_3|=|r-r^\ast|v_3<e^{-3\kappa}/4$,
	the three coordinates have absolute values less than $1/2$,
	$e^{-3\kappa}/4$ and $3/4$, respectively, for large $l$.
	Since $a(t,s)=d_{-\kappa}a(t^\ast,s^\ast)$, for every $y\in I_x$ we get
	\[
	\|a(t,s)u(y,f(y))(-b,-a,q)^\top\|
	<e^{-\kappa}.
	\]
	Hence $I_x\subset B(t,s)$.

    \end{proof}
	For a constant $T_1(J)$ fixed below, let
	\[
	B^\ast(t,s):=\begin{cases}
		\displaystyle\bigcup_x I_x,&t+s\geq T_1(J),\\
		\varnothing, &t+s<T_1(J),
	\end{cases}
	\]    
	where we choose exactly one good point $x$ in each good full partition interval and one corresponding
	vector $(v_1, v_2, v_3)^\top$ as above, and take the union over the chosen points.

	Following \cite[Proof of Proposition~3.1]{ChowYang2024}, let us fix $h_0\in C_c^\infty(\X)$ and choose $L$ in the definition of partition intervals as follows:
	\begin{equation}\label{eq: choice of L,beta}
	0\leq h_0\leq1,\qquad \supp h_0\subset\mathcal M,\qquad
	\beta:=\int_{\X} h_0(\Lambda)\,dm_{\X}(\Lambda)>0, L=32/\beta,
	\end{equation} where $\mathcal{M}$ is as in the definition of good points.
	 Let
	\[
	E(t,s):=\{x\in J:a(t^\ast,s^\ast)u(x,f(x))
    \Z^3\in\mathcal M\},
	\] which contains all the good points by definition.

    \begin{lemma}
    Let $(t,s)\in\mathcal{R}_{l}$ and $\kappa=\kappa(l)$. Then
        \begin{equation}\label{eq: pruned measure}
		|B^\ast(t,s)|
		\gg |J|e^{-3\kappa}\qquad(t+s\geq T_1(J)),
	\end{equation}
    and therefore, 
    \begin{equation}\label{eq: pruned divergence}
		\sum_{(t,s)\in\cR}|B^\ast(t,s)|
		=\infty.
	\end{equation}
    
    \end{lemma}
	\begin{proof} Since $\kappa=O(\log l)$ and $l\asymp t \asymp s$, we have $\kappa=O(\log(t+s))$. Increasing
	$T_0$ independently of $J$ if necessary gives
	\begin{equation}\label{eq: rel imp}
	2s^\ast+t^\ast=2s+t-3\kappa\geq\tfrac{t+s}{2}
	\qquad(t+s\geq T_0).
	\end{equation}
	As $t^\ast\geq t\asymp t+s$, we choose
	\[
	T_1(J)\geq\max\left\{T_0,\,2\log\tfrac{8L}{\beta|J|}\right\}
	\]
	large enough that, for every $(t,s)\in\cR$ with $t+s\geq T_1(J)$,
	\begin{equation}\label{eq: equidistribution error}
		\left|\int_Jh_0(a(t^\ast,s^\ast)u(x,f(x)))\,dx-\beta|J|\right|
		\leq C_{f,I}e^{-\eta t^\ast}\|h_0\|_{C_\b^m}
		\leq\tfrac{\beta|J|}{2},
	\end{equation}
	where the first inequality is \eqref{eq: effective input} from Theorem \ref{thm: effective}. 
	 From \eqref{eq: equidistribution error}, since $h_0\leq\mathbf1_{\mathcal{M}}$, it follows that
	\[
	|E(t,s)|\geq\int_Jh_0(a(t^\ast,s^\ast)u(x,f(x)))\,dx
	\geq\tfrac{\beta|J|}{2}.
	\]
	Let $J_{\mathrm{good}}$ and $J_{\mathrm{bad}}$ be the unions of the
	good and bad full partition intervals, respectively. If a partition
	interval is bad, its points in $E(t,s)$ must lie within
	$2e^{-2s^\ast-t^\ast}$ of its endpoints. Since the full partition intervals
	are disjoint subsets of $J$, each of length $L e^{-2s^\ast-t^\ast}$,
	\[
	|E(t,s)\cap J_{\mathrm{bad}}|
	\leq4e^{-2s^\ast-t^\ast}\#\{\Delta:\Delta\text{ is a bad interval}\}
	\leq\tfrac{4|J|}{L}\leq\tfrac{\beta|J|}{8},
	\]
	where the last inequality follows from $L=32/\beta$.
	Let $J':=J\setminus(J_{\mathrm{good}}\cup J_{\mathrm{bad}})$.
	This is the residual interval at the end of $J$ after fitting in the
	full partition intervals.

By \eqref{eq: rel imp} and the choice of $T_1(J)$,
	\begin{equation*}
		|J'|<L e^{-2s^\ast-t^\ast}\leq L e^{-(t+s)/2}
		\leq L e^{-T_1(J)/2}\leq\tfrac{\beta|J|}{8}.
	\end{equation*}
	Since $J=J_{\mathrm{good}}\cup J_{\mathrm{bad}}\cup J'$,
	\[
	\tfrac{\beta|J|}{4}\leq |E(t,s)\cap J_{\mathrm{good}}|
	\leq\#\{\Delta:\Delta\text{ is a good interval}\}\,L e^{-2s^\ast-t^\ast}.
	\]
Thus,
	\[
	\#\{\Delta:\Delta\text{ is a good interval}\}
	\geq\tfrac{\beta}{4L}|J|e^{2s^\ast+t^\ast}.
	\]
	
	The selected intervals $I_x$ are pairwise disjoint and each has
	length $e^{-2s-t}/2$. Since
	$e^{-3\kappa}=e^{-2s-t}e^{2s^\ast+t^\ast}$, we get
	$$		|B^\ast(t,s)|\geq\tfrac{\beta}{8L}|J|e^{-3\kappa}\gg |J| e^{-3\kappa},$$ since $\beta/(8L)=\beta^2/256>0$ is fixed independently of $J$. This shows the first conclusion.
Moreover, using \eqref{eq: time count}, \eqref{eq: kappa bounds} and the above lower bound, we obtain
	$$
		\sum_{(t,s)\in\cR}|B^\ast(t,s)|
		\gg |J|\sum_{\substack{l\in3\N\\l\ \mathrm{large}}}
		le^{-3\kappa(l)}=\infty.
	$$
    \end{proof}

	\subsection{Second moment estimate}
	Let $(t,s),(t',s')\in\cR$ be distinct, with
	$B^\ast(t,s)\neq\varnothing$ and $B^\ast(t',s')\neq\varnothing$.
	By symmetry, we may assume
	that $2s'+t'\geq2s+t$. Let us write $\kappa=\kappa(l)$,
	$\kappa'=\kappa(l')$, and let
	\begin{equation}\label{eq: time difference}
		d:=(2s'+t')-(2s+t)\geq0.
	\end{equation} Let $I_x$ be one of the intervals chosen in the definition of
	$B^\ast(t,s)$. Each full partition interval for $(t',s')$ has
	length $L e^{3\kappa'}e^{-2s'-t'}$. Among those intersecting $I_x$, at most
	two extend beyond its endpoints. The others are disjoint and contained
	in $I_x$, so the number of full partition intervals intersecting $I_x$ is at most
	\[
	2+\left\lfloor\tfrac{|I_x|}{L e^{3\kappa'}e^{-2s'-t'}}\right\rfloor.
	\]
	We consider the two cases as in \cite[\S3.3]{ChowYang2024}. 
	
	\noindent\textbf{Case (i): $d\geq c_3(2s+t)$.} Each partition interval contains at most one of the intervals defining $B^\ast(t',s')$.
	Each such interval has length $e^{-2s'-t'}/2$. Consequently,
	\begin{equation}\label{eq: component intersection}
		\begin{split}
			|I_x\cap B^\ast(t',s')|
			&\leq\left(2+\left\lfloor
			\tfrac{|I_x|}{L e^{3\kappa'}e^{-2s'-t'}}
			\right\rfloor\right)\tfrac{e^{-2s'-t'}}2\\
			&\leq\tfrac{|I_x|}{2L}e^{-3\kappa'}+e^{-2s'-t'}\ll |I_x|e^{-3\kappa'}+e^{-2s'-t'}.
		\end{split}
	\end{equation}
	By \eqref{eq: time difference}, the assumption of this case gives
	\[
	d\geq\tfrac{c_3}{1+c_3}(2s'+t')
	\geq\tfrac{c_3}{1+c_3}l',
	\]
	where the last inequality follows from  $s'+t'=l'+\kappa'$ and
	$\kappa'\geq1$ in \eqref{eq: kappa bounds}. Thus,
	\[
	e^{-d}\ll(l')^{-3}\overset{\eqref{eq: kappa bounds}}{\leq} e^{-3\kappa'}, \text{ hence}\quad
	e^{-2s'-t'}\overset{\eqref{eq: time difference}}{=}2|I_x|e^{-d}\ll |I_x|e^{-3\kappa'}.
	\]
	From \eqref{eq: component intersection} and the above estimates, we get
	\begin{equation}\label{eq: interval intersection bound}
		|I_x\cap B^\ast(t',s')|\ll |I_x|e^{-3\kappa'}.
	\end{equation}
	Summing \eqref{eq: interval intersection bound} over the selected intervals $I_x$ defining $B^\ast(t,s)$ and using \eqref{eq: pruned measure}
	for the pair $(t',s')$, we get
	\begin{equation}\label{eq: far intersections}
		\begin{split}
			|B^\ast(t,s)\cap B^\ast(t',s')|
			&\ll |B^\ast(t,s)|e^{-3\kappa'}\ll |J|^{-1}|B^\ast(t,s)|\,|B^\ast(t',s')|.
		\end{split}
	\end{equation}
	
	\noindent\textbf{Case (ii): $0\leq d<c_3(2s+t)$.}
	Since $c_1s\leq t\leq c_2s$ and $c_1s'\leq t'\leq c_2s'$,
	\eqref{eq: time difference} and the assumption of this case give
	\[
	\begin{split}
		(2+c_1)s&\leq2s+t\leq2s'+t'\leq(2+c_2)s',\\
		(2+c_1)s'&\leq2s'+t'<(1+c_3)(2s+t)
		\leq(1+\delta/4)(2+c_2)s,
	\end{split}
	\]  where $\delta$ is as chosen in \eqref{eq: choice of constants}.
	These inequalities give
	\[
	\tfrac{2+c_1}{2+c_2}\leq\tfrac{s'}s
	<\tfrac{(2+c_2)(1+\delta/4)}{2+c_1}.
	\]
	By \eqref{eq: choice of constants}, $|s'-s|<\delta s$.
	In Case (ii), \eqref{eq: choice of constants} gives
	$d<c_3(2s+t)=\tfrac\delta4(2s+t)$.
	Using $t'-t=d-2(s'-s)$ from \eqref{eq: time difference}, we obtain
	\[
	|t'-t|\leq d+2|s'-s|
	<\tfrac\delta4(2s+t)+2\delta s
	\leq\left(\tfrac{2+c_2}{4}+2\right)\delta s<3\delta s,
	\]
	where the last inequality follows from \eqref{eq: choice of constants}.
	Consequently,
	\begin{equation}\label{eq: nearby times}
		|t'-t|<3\delta s,\qquad
		|t'-t|+|s'-s|<4\delta s,\qquad s'\asymp s.
	\end{equation}

  For completeness, we give the remainder of the proof, following \cite{ChowYang2024} and \cite{KM99} with minor modifications.
	For $k\geq1$, let $D_k:=D(e^{-k}):=\{\Lambda\in \X:\lambda_1(\Lambda)\leq e^{-k}\}$ and let $F_k\in C_\b^\infty(\X)$ be as chosen in \cite[\S3.3, Case~(ii)]{ChowYang2024} (see also \cite[proof of Theorem~1.1]{KM18}).
	Then $0\leq F_k\leq1$, $F_k=1$ on $D_k$,
	and, with constants independent of $k$,
	\begin{equation}\label{eq: cusp smoothing}
		\int_\X F_k\,dm_\X\ll e^{-3k},\qquad
		\|F_k\|_{C_\b^m}\ll1,\qquad
		\|F_k\|_{2,m'}\ll e^{-3k/2}.
	\end{equation}
	Here $m'$ is the fixed derivative order in the exponential mixing
	estimate below, and $\|\cdot\|_{2,m'}$ is the norm defined in
	\S\ref{subsec: differential norms}.
	
	Let us define
	$
	h(y):=F_\kappa(y)F_{\kappa'}(gy),\qquad y\in \X,$
	where $g=a(t'-t,s'-s).$
	Since $B^\ast(t,s)\subset B(t,s)$, we have
	$a(t,s)u(x,f(x))\in D_\kappa$ for every $x\in B^\ast(t,s)$,
	and similarly for the pair $(t',s')$.
	Note that $h\big(a(t,s)u(x,f(x))\big)=1$ on
	$B^\ast(t,s)\cap B^\ast(t',s')$. Hence
	\begin{equation}\label{eq: intersection majorant}
		|B^\ast(t,s)\cap B^\ast(t',s')|
		\leq\int_Jh\big(a(t,s)u(x,f(x))\big)\,dx.
	\end{equation}
	By \eqref{eq: equidistribution norm bounds},
	\eqref{eq: diagonal adjoint norm} and \eqref{eq: cusp smoothing},
	we obtain
	\begin{equation*}
		\begin{split}
			\|h\|_{C_\b^m}
			\ll\|F_\kappa\|_{C_\b^m}\|F_{\kappa'}\circ g\|_{C_\b^m}
			\ll\max\{1,\|\operatorname{Ad}(g)\|_{\mathrm{op}}\}^m
			&\leq e^{2m(|t'-t|+|s'-s|)}.
		\end{split}
	\end{equation*}
	Therefore \eqref{eq: nearby times}, $t\geq c_1s$, and the choice
	$\delta<\eta c_1/(16m)$ imply
	$
	e^{-\eta t}\|h\|_{C_\b^m}
	\ll e^{-(\eta c_1-8m\delta)s}
	\leq e^{-\eta c_1s/2}.
	$
	Applying \eqref{eq: effective input} to $h$, we obtain
	\begin{equation}\label{eq: pair equidistribution}
		\left|\int_Jh\big(a(t,s)u(x,f(x))\big)\,dx
		-|J|\int_\X h\,dm_\X\right|
		\ll e^{-\eta c_1s/2}.
	\end{equation}
	
	By exponential mixing, see \cite[Corollary~3.5]{KM99} and
	\cite[Equation~(EM)]{KM18}, there exist $\eta_{\mathrm{mix}}>0$ and
	$m'\in\N$ such that
	\begin{equation}\label{eq: pair mixing}
		\begin{split}
			&\left|\int_{\X} h\,dm_\X
			-\left(\int_{\X}F_\kappa\,dm_\X\right)
			\left(\int_{\X}F_{\kappa'}\,dm_\X\right)\right|\\
			&\qquad\overset{\eqref{eq: cusp smoothing}}{\ll}
			e^{-\eta_{\mathrm{mix}}\max\{|t'-t|,|s'-s|\}}
			e^{-3\kappa/2}e^{-3\kappa'/2}\leq\tfrac12 e^{-\eta_{\mathrm{mix}}\max\{|t'-t|,|s'-s|\}}
			\bigl(e^{-3\kappa}+e^{-3\kappa'}\bigr).
		\end{split}
	\end{equation}
	Choose $0<\eta'\leq\min\{\eta c_1/2,\eta_{\mathrm{mix}}\}$.
	By \eqref{eq: cusp smoothing} and \eqref{eq: pruned measure},
	\[
	\begin{split}
		|J|\left(\int_\X F_\kappa\,dm_\X\right)
		\left(\int_\X F_{\kappa'}\,dm_\X\right)
		&\ll |J|e^{-3\kappa}e^{-3\kappa'}\ll |J|^{-1}|B^\ast(t,s)|\,|B^\ast(t',s')|.
	\end{split}
	\]
	Combining \eqref{eq: intersection majorant},
	\eqref{eq: pair equidistribution}, and \eqref{eq: pair mixing} with
	this bound, and using \eqref{eq: pruned measure}, gives
	\begin{equation}\label{eq: near intersections}
		\begin{split}
			|B^\ast(t,s)\cap B^\ast(t',s')|
			\ll{}&|J|^{-1}|B^\ast(t,s)|\,|B^\ast(t',s')|+e^{-\eta's}\\
			&+e^{-\eta'\max\{|t'-t|,|s'-s|\}}
			\bigl(|B^\ast(t,s)|+|B^\ast(t',s')|\bigr).
		\end{split}
	\end{equation}
	\subsection{Finishing the proof} Note that the implied constants in \eqref{eq: far intersections} and
	\eqref{eq: near intersections} are independent of $J$ and of the pairs. For $N\in\N$, let
	\[
	\cR(N):=\{(t,s)\in\cR:t+s\leq N\},\qquad
	S_N:=\sum_{(t,s)\in\cR(N)}|B^\ast(t,s)|.
	\]
	In Case (i), \eqref{eq: far intersections} contains only the product
	term appearing in \eqref{eq: near intersections}. Summing this term
	over all pairs gives
	\[
	|J|^{-1}\sum_{(t,s),(t',s')\in\cR(N)}
	|B^\ast(t,s)|\,|B^\ast(t',s')|=|J|^{-1}S_N^2.
	\]
	In Case (ii), since $c_1s\leq t\leq c_2s$, for each fixed $s$ there
	are $O(s)$ choices of $t$. Moreover,
	\eqref{eq: nearby times} gives $O(s^2)$ choices of $(t',s')$ for each
	$(t,s)$. Thus, summing the terms $e^{-\eta's}$ in
	\eqref{eq: near intersections} over the distinct pairs in Case (ii),
	\[
	\sum_{\substack{(t,s),(t',s')\in\cR(N)\\
			(t,s)\ne(t',s')\\
			0\leq(2s'+t')-(2s+t)<c_3(2s+t)}}e^{-\eta's}
	\ll\sum_{s\geq1}s^3e^{-\eta's}<\infty.
	\]
	Also, uniformly in $(t,s)\in\Z^2$, $\sum_{(t',s')\in\Z^2}
			e^{-\eta'\max\{|t'-t|,|s'-s|\}}=1+\sum_{r\geq1}8r e^{-\eta'r}<\infty.$
	Hence, by symmetry,
	\[
	\begin{split}
		&\sum_{(t,s),(t',s')\in\cR(N)}
		e^{-\eta'\max\{|t'-t|,|s'-s|\}}
		\bigl(|B^\ast(t,s)|+|B^\ast(t',s')|\bigr)\\
		&\quad=2\sum_{(t,s)\in\cR(N)}|B^\ast(t,s)|
		\sum_{(t',s')\in\cR(N)}
		e^{-\eta'\max\{|t'-t|,|s'-s|\}}
		\ll S_N.
	\end{split}
	\]
	This bounds the sum of the last term in \eqref{eq: near intersections}
	over the pairs in Case (ii). For the diagonal pairs, the sum is just $S_{N}$.
	Combining these bounds, we obtain
	\begin{equation}\label{eq: second moment}
		\sum_{(t,s),(t',s')\in\cR(N)}|B^\ast(t,s)\cap B^\ast(t',s')|
		\ll |J|^{-1}S_N^2+S_N+1.
	\end{equation}
	By \eqref{eq: pruned divergence}, $S_N\to\infty$. Therefore, for all
	sufficiently large $N$ depending on $J$, the right side of
	\eqref{eq: second moment} is at most $C|J|^{-1}S_N^2$, where $C$
	is independent of $J$. Applying \cite[Lemma~3.2]{ChowYang2024} with
	the probability measure $\nu(A)=|A|/|J|$ on $J$, we obtain
	\begin{equation*}
		\left|J\cap\limsup_{(t,s)\in\cR}B(t,s)\right|
		\geq\left|\limsup_{(t,s)\in\cR}B^\ast(t,s)\right|
		\geq C^{-1}|J|.
	\end{equation*}
	Since this holds for every subinterval $J\subset I$ with the same
	$C$, \cite[Lemma~3.3]{ChowYang2024} gives
	\[
	\left|\limsup_{(t,s)\in\cR}B(t,s)\right|=|I|.
	\]
By Lemma~\ref{lem: dani}, we have $|W^\times(\psi)\cap I|=|I|$, which establishes Theorem~\ref{main thm}.

\medskip

{\small
\subsection*{Acknowledgements}
The first author cordially thanks Victor Beresnevich for introducing the problem to her and explaining the difficulties. The authors thank Lei Yang for communicating about the changes in \cite[Theorem 1.3]{Yang2025}. The authors also thank Paul Nelson enormously for helpful discussion regarding some dynamical arguments.

\subsection*{AI disclosure}
The paper is written without help of any AI. After finishing, the authors used ChatGPT to revise the article.
}

	\bibliographystyle{plain}
	\bibliography{inhomosim}

\begin{thebibliography}{10}

\bibitem{BL2007}
Dzmitry Badziahin and Jason Levesley.
\newblock A note on simultaneous and multiplicative {Diophantine} approximation
  on planar curves.
\newblock {\em Glasgow Mathematical Journal}, 49(2):367--375, 2007.

\bibitem{BD_upcoming}
Victor Beresnevich and Shreyasi Datta.
\newblock How close can rational points get to a manifold?, 2026.
\newblock In press, \url{https://arxiv.org/abs/2610.06422}.

\bibitem{BDY2026}
Victor Beresnevich, Shreyasi Datta, and Lei Yang.
\newblock Weighted {Diophantine} approximation on manifolds, 2026.
\newblock Preprint, \url{https://arxiv.org/abs/2602.11045v1}.

\bibitem{BDV2007}
Victor Beresnevich, Detta Dickinson, and Sanju Velani.
\newblock {Diophantine} approximation on planar curves and the distribution of
  rational points.
\newblock {\em Annals of Mathematics}, 166(2):367--426, 2007.
\newblock With an appendix by R. C. Vaughan.

\bibitem{BHV2020}
Victor Beresnevich, Alan Haynes, and Sanju Velani.
\newblock Sums of reciprocals of fractional parts and multiplicative
  {Diophantine} approximation.
\newblock {\em Memoirs of the American Mathematical Society}, 263(1276), 2020.

\bibitem{BNY22}
Victor Beresnevich, Erez Nesharim, and Lei Yang.
\newblock Winning property of badly approximable points on curves.
\newblock {\em Duke Math J.}, 171(14):2841--2880, 2022.

\bibitem{BRV-expo}
Victor Beresnevich, Felipe Ram{\'i}rez, and Sanju Velani.
\newblock Metric {Diophantine} approximation: aspects of recent work.
\newblock In Dzmitry Badziahin, Alexander Gorodnik, and Norbert Peyerimhoff,
  editors, {\em Dynamics and Analytic Number Theory}, volume 437 of {\em London
  Mathematical Society Lecture Note Series}, pages 1--95. Cambridge University
  Press, 2017.

\bibitem{BV2007}
Victor Beresnevich and Sanju Velani.
\newblock A note on simultaneous {Diophantine} approximation on planar curves.
\newblock {\em Mathematische Annalen}, 337(4):769--796, 2007.

\bibitem{BY2023}
Victor Beresnevich and Lei Yang.
\newblock {Khintchine}'s theorem and {Diophantine} approximation on manifolds.
\newblock {\em Acta Mathematica}, 231(1):1--30, 2023.

\bibitem{BKM}
V.~Bernik, D.~Kleinbock, and G.~A. Margulis.
\newblock {Khintchine}-type theorems on manifolds: the convergence case for
  standard and multiplicative versions.
\newblock {\em International Mathematics Research Notices}, 2001(9):453--486,
  2001.

\bibitem{CSTY2026}
Sam Chow, Rajula Srivastava, Niclas Technau, and Han Yu.
\newblock Rational points in hyperbolic regions and multiplicative
  {Diophantine} approximation on manifolds, 2026.
\newblock Preprint, \url{https://arxiv.org/abs/2602.11012}.

\bibitem{CT2019}
Sam Chow and Niclas Technau.
\newblock Higher-rank {Bohr} sets and multiplicative {Diophantine}
  approximation.
\newblock {\em Compositio Mathematica}, 155(11):2214--2233, 2019.

\bibitem{ChowYang2024}
Sam Chow and Lei Yang.
\newblock Effective equidistribution for multiplicative {Diophantine}
  approximation on lines.
\newblock {\em Inventiones Mathematicae}, 235:973--1007, 2024.

\bibitem{Chow-Yu-hypersurface}
Sam Chow and Han Yu.
\newblock Moment transference principles and multiplicative {Diophantine}
  approximation on hypersurfaces, 2025.
\newblock Preprint, version 2, \url{https://arxiv.org/abs/2408.10911v2}.

\bibitem{EKL}
Manfred Einsiedler, Anatole Katok, and Elon Lindenstrauss.
\newblock Invariant measures and the set of exceptions to {Littlewood}'s
  conjecture.
\newblock {\em Annals of Mathematics}, 164(2):513--560, 2006.

\bibitem{Gallagher1962}
P.~X. Gallagher.
\newblock Metric simultaneous {Diophantine} approximation.
\newblock {\em Journal of the London Mathematical Society}, 37(1):387--390,
  1962.

\bibitem{Huang2015}
Jing-Jing Huang.
\newblock Rational points near planar curves and {Diophantine} approximation.
\newblock {\em Advances in Mathematics}, 274:490--515, 2015.

\bibitem{HS2023}
Mumtaz Hussain and Johannes Schleischitz.
\newblock {Jarn\'ik} type theorems on manifolds.
\newblock {\em Bulletin of the Australian Mathematical Society},
  108(3):391--405, 2023.

\bibitem{KL2023}
Osama Khalil and Manuel Luethi.
\newblock Random walks, spectral gaps, and {Khintchine}'s theorem on fractals.
\newblock {\em Inventiones Mathematicae}, 232(2):713--831, 2023.

\bibitem{KM96}
D.~Y. Kleinbock and G.~A. Margulis.
\newblock Bounded orbits of nonquasiunipotent flows on homogeneous spaces.
\newblock In {\em Sinai's Moscow Seminar on Dynamical Systems}, volume 171 of
  {\em American Mathematical Society Translations, Series 2}, pages 141--172.
  American Mathematical Society, Providence, RI, 1996.

\bibitem{KM98}
D.~Y. Kleinbock and G.~A. Margulis.
\newblock Flows on homogeneous spaces and {Diophantine} approximation on
  manifolds.
\newblock {\em Annals of Mathematics}, 148(1):339--360, 1998.

\bibitem{KM99}
Dmitry Kleinbock and Gregory Margulis.
\newblock Logarithm laws for flows on homogeneous spaces.
\newblock {\em Inventiones Mathematicae}, 138(3):451--494, 1999.

\bibitem{KM18}
Dmitry Kleinbock and Gregory Margulis.
\newblock Erratum to: {Logarithm} laws for flows on homogeneous spaces.
\newblock {\em Inventiones Mathematicae}, 211(2):855--862, 2018.

\bibitem{LM2023}
Elon Lindenstrauss and Amir Mohammadi.
\newblock Polynomial effective density in quotients of {$\mathbb H^3$} and
  {$\mathbb H^2\times\mathbb H^2$}.
\newblock {\em Inventiones Mathematicae}, 231(3):1141--1237, 2023.

\bibitem{Yang2025}
Lei Yang.
\newblock Effective version of {Ratner}'s equidistribution theorem for
  {$\mathrm{SL}(3,\mathbb{R})$}.
\newblock {\em Annals of Mathematics}, 202(1):189--264, 2025.

\end{thebibliography}
	
\end{document}